\documentclass[journal]{IEEEtran}
\usepackage[T1]{fontenc}
\usepackage{amsmath,amssymb,amsthm,graphicx,booktabs,cite,array}
\newtheorem{proposition}{Proposition}
\title{An Efficient Physics-Guided Method\\for Large-Scale Unit Commitment}
\author{Yuntao~JU and Jing~Xu%
\thanks{Yuntao JU is with North China University of Technology, Beijing, China (e-mail: juyuntaomail@163.com).}%
\thanks{Jing Xu is with Shanxi Energy Internet Research Institute, Taiyuan, China (e-mail: j.xu\_12@hotmail.com).}%
\thanks{Corresponding author: Yuntao JU.}}
\begin{document}
\maketitle
\thispagestyle{empty}
\begin{abstract}
Moving from hourly to 15-min day-ahead scheduling quadruples the
number of binary variables for thermal commitment and pumped-storage
modes. Within a fixed time budget, we seek a low-cost feasible schedule and
a lower bound on the optimal cost. We coordinate thermal startups
with pumped-storage operation by checking reserve margins, ramp
limits, reservoir headroom, and transmission flows. To reduce dispatch costs, we shift
output between thermal units over consecutive intervals while
respecting ramp and transmission limits. An aggregated linear program
supplies prices for ranking units. We map these prices back to the
96 dispatch intervals and solve a dynamic program for each thermal
and pumped-storage unit to evaluate a Lagrangian lower bound.
We ran the method three times on each of eight systems. All 24
single-threaded cold starts yielded feasible schedules with computed
relative gaps below 0.3\% under the stated numerical checks.
Median wall times ranged from 0.324 to 4.034~s. The largest
synthetic system, with 1,500 thermal units, 144 pumped-storage units,
and 80 monitored transmission interfaces, took a median of 0.555~s.
\end{abstract}
\section{Introduction}
\label{sec:introduction}

A thermal unit needed at peak demand may have to start while
demand is still low. Its minimum output then competes with that of
units already online. A pumped-storage unit could absorb the surplus,
provided that its reservoir has room for a complete pumping block and
that the transfer respects the limits on the intervening transmission
sections. These decisions are coupled in unit commitment (UC), which
determines the operating states and dispatch of generating units over
a scheduling horizon. The IEEE task force on security-constrained UC
identifies storage participation and subhourly scheduling as two
sources of increasing model complexity~\cite{chen2023scuc}. At a
15-min resolution, a day-ahead scheduler must coordinate these choices
over 96 intervals. Once a feasible schedule is available, the operator
also needs to know how much additional search might save before
the market closes.

For thermal units, Carri{\'o}n and Arroyo developed an efficient
mixed-integer linear programming formulation of commitment and
dispatch~\cite{carrion2006}. Detailed startup and shutdown ramp
trajectories can further restrict the output available near a
transition~\cite{morales2013ramping}. Knueven et al.\ showed how the
choice of production bounds, cost representation, and other formulation
components affects computational performance~\cite{knueven2020formulations}.
The same physical limits also help guide a search for operating states.
For example, checking the minimum output over a compulsory on-interval
can rule out a proposed startup before solving a dispatch problem.

Pumped storage links that startup decision to energy use several hours
later. Chyong and Newbery studied the role of pumped storage in joint
commitment and dispatch in Great Britain~\cite{chyong2022}. A
configuration model for the Midcontinent Independent System Operator's
day-ahead market explicitly links the idle, pumping, and generating
states to reservoir
energy~\cite{huang2022pumped}. Tang et al.\ derived inequalities that
exploit minimum charging and discharging durations in network-constrained
UC~\cite{tang2019storage}. For storage models including reserves,
Elgersma et al.\ derived convex hull descriptions for a single
period~\cite{elgersma2026storage}. In a schedule with fixed pumping
power, the shortest admissible pumping block requires a specific amount
of empty reservoir capacity. A candidate may therefore have to generate
before the low-load interval to create that space, and it must still
reach the prescribed terminal energy.

The location of the units matters even when their costs and capacities
are similar. Fu et al.\ described how large-scale UC implementations
coordinate commitment with network subproblems~\cite{fu2013scuc}.
One way to limit the size of those subproblems is to select which
violated transmission constraints to add at each
iteration~\cite{xavier2019filtering}. Another is to bound feasible
injections and use the vertices of an enclosing box to identify
redundant constraints~\cite{he2026screening}. Section sensitivities also
provide information before a violation occurs. If two units can supply
the same increment of power, their sensitivities indicate which choice
leaves more room on a heavily loaded section. This observation motivates
our use of flow direction in startup ordering and redispatch.

Historical schedules can guide variable fixing. A learning model can
predict commitment states and screen them for logical consistency
before fixing them~\cite{shekeew2023reduction}. Clustering past net
loads and their UC solutions can reduce both the number of variables
and the number of network constraints~\cite{zhou2025reduction}.

Without historical schedules, the search can start from a continuous
relaxation or directly from the operating constraints. Ma et al.\
used fractional commitment values to define neighborhoods and induce
integer decisions~\cite{ma2020rbns}. Xiong et al.\ combined first-order solutions of linear programs
(LPs) with successive fixing and temporal consistency
checks~\cite{xiong2026fix}.
Regev et al.\ extended relaxation and rounding to long planning
horizons and hydro-generator scheduling~\cite{regev2026rruc}.
Kempke et al.\ instead propagated constraints to fix variables before
solving a continuous problem~\cite{kempke2025heuristic}. In systems
with pumped storage, early fixing must account for two opposing
effects of pumping. It absorbs minimum thermal generation but raises
the capacity needed to meet demand and reserve.

A small cost difference between two schedules says little about
how close either is to the optimum. Lagrangian relaxation provides
a lower bound by assigning prices to system
couplings~\cite{muckstadt1977}. In thermal scheduling, this decomposition
allows unit operating decisions to be evaluated
separately~\cite{bard1988}. The choice of which constraints to retain
affects the coordination effort. Raghunathan et al.\ retained penalized
reserve and transmission constraints in subproblems for subhourly
UC~\cite{raghunathan2022soft}.

Hou et al.\ used dynamic programming
(DP) to reconcile price-based commitment decisions with unit timing
constraints, then solved a fixed-commitment LP to measure system
violations~\cite{hou2024lr}. In our method, the main candidate
constructor selects operating states from physical margins. The device
DPs minimize relaxed costs to assess the quality of the incumbent.

Coarser models can reduce the cost of estimating prices. Wu et al.\ used
an hourly LP to initialize decisions and multipliers for quarter-hourly
UC~\cite{wu2022subhourly}. On the equipment side, heterogeneous
clustering replaces similar units with a smaller set of aggregate
representations~\cite{palmintier2014cluster}. The resulting flexibility
depends on how power is distributed among the online units. For
example, an individual unit at its output limit cannot contribute
additional upward movement even if its cluster has spare
capacity~\cite{hiddenflex2019}.

A second commitment problem can translate cluster counts into
individual operating states~\cite{meus2018clustered}. Najafi et al.\
strengthened aggregate output and ramp limits in a two-stage
procedure~\cite{najafi2026clustered}. For identical units, Zhang
et al.\ established conditions under which aggregation preserves
the optimum~\cite{zhang2025aggregation}.

Our pricing LP can group dissimilar units and combine several
dispatch periods, so its optimum need not be a lower bound for
the original problem. We use its multipliers to rank units and
evaluate the Lagrangian on each device over all 96 periods.
Thus the time resolution used to estimate prices can change
without changing the horizon or time step of the bound calculation.

For deterministic UC with pumped storage, thermal reserve, and
linear transmission limits, we make three contributions.
\begin{enumerate}
\item We coordinate storage mode blocks and thermal startups by
tracking residual demand, minimum generation, ramp reachability, and
the direction of section flows. The resulting patterns can be dispatched
by a full-horizon LP or by a sequential procedure with flow repair.
\item We derive a continuous improvement step that transfers power
between thermal units over a contiguous block of periods. Constant
increments preserve interior ramp differences. Boundary ramps and
section margins limit the step. Starting from a feasible trajectory,
the update preserves feasibility and cannot increase cost under convex
offers.
\item We evaluate the lower bound by dynamic programming and
strengthen it for small systems by retaining additional coupling
constraints. We show how to use a positive bound and a verified
schedule to limit relative suboptimality.
\end{enumerate}

\section{Problem Formulation and Physical Structure}
\label{sec:model}

Thermal units and pumped storage jointly serve a prescribed load
over $T=96$ periods of duration $\Delta t=0.25$ h. Following the
mixed-integer linear approach to unit commitment~\cite{carrion2006},
we model startup costs, operating limits, ramping, minimum mode
durations, storage inventory, reserve, and monitored transmission
sections. These constraints guide the construction of operating
patterns in Section~\ref{sec:method}.

\subsection{Scheduling Data and Notation}

We construct the model directly from the unit data, initial
conditions, piecewise-linear offers, storage parameters, load
profile, and branch sensitivities and offsets. Demand and equipment
availability are deterministic. The balance equations use the
supplied net demand directly, with no dispatch-dependent loss term.

Period zero denotes the state immediately before the horizon.
Minimum durations are positive integer counts of periods. Power is
measured in MW, stored energy in MWh, and ramp limits in MW per
period. Multiplication by $\Delta t$ converts power to energy.
Table~\ref{tab2:notation} lists the principal symbols.

\begin{table}[t]
\caption{Principal Notation}
\label{tab2:notation}
\centering\small
\begin{tabular}{@{}>{\raggedright\arraybackslash}p{0.25\columnwidth}>{\raggedright\arraybackslash}p{0.69\columnwidth}@{}}
\toprule
Symbol & Meaning \\
\midrule
$\mathcal G,\mathcal S$ & Thermal and pumped-storage units \\
$\mathcal K,\mathcal T$ & Monitored sections and scheduling periods \\
$D_t,\Delta t$ & Demand and period duration \\
$u_{it},v_{it},w_{it}$ & Thermal on, startup, and shutdown indicators \\
$p_{it}$ & Thermal output \\
$c_{st},d_{st}$ & Storage pumping and generating indicators \\
$g_{st},q_{st},E_{st}$ & Storage generation, net injection, and end-of-period energy \\
$F_i,F_s^S$ & Thermal and storage generating offers \\
$H_{ki},O_{kt}$ & Section injection sensitivity and flow offset \\
$z,y$ & Discrete operating states and continuous variables \\
$C^\star,U,L$ & Optimal cost, accepted feasible cost, and eligible lower bound \\
\bottomrule
\end{tabular}
\end{table}

\subsection{Decision Variables and Operating Costs}

Let $\mathcal G$, $\mathcal S$, $\mathcal K$, and
$\mathcal T=\{1,\ldots,T\}$ denote the sets of thermal units, storage
units, monitored sections, and periods. For thermal unit $i$, the binary
variable $u_{it}$ denotes commitment, $p_{it}$ denotes output, and
$v_{it},w_{it}\in[0,1]$ indicate startup and shutdown. For storage unit
$s$, binary variables $c_{st}$ and $d_{st}$ denote pumping and generation,
respectively. Its generating output is $g_{st}$, net injection is
$q_{st}$, and energy at the end of the period is $E_{st}$.
Positive $q_{st}$ supplies power and negative $q_{st}$ absorbs it.

Thermal operating cost is represented by a convex piecewise-linear
on-state offer $F_i(p)$ with five segments over
$[\underline P_i,\overline P_i]$. For segment $\ell$, its slope
$a_{i\ell}$ and intercept $b_{i\ell}$ are obtained from consecutive
cumulative cost points. In detail, let $x_{i0}=\underline P_i$ and let
$x_{i\ell}=x_{i,\ell-1}+W_{i\ell}$ for positive segment widths
$W_{i\ell}$, with $x_{i5}=\overline P_i$. If $B_{i\ell}$ is the
cumulative offered cost at $x_{i\ell}$, then
\begin{equation}
 \begin{aligned}
 a_{i\ell}&=\frac{B_{i\ell}-B_{i,\ell-1}}{W_{i\ell}},\\
 b_{i\ell}&=B_{i,\ell-1}-a_{i\ell}x_{i,\ell-1}.
 \end{aligned}
 \label{eq2:offer-coefficients}
\end{equation}
Convexity gives $F_i(p)=\max_\ell\{a_{i\ell}p+b_{i\ell}\}$
on the admissible on-state output interval. The offer includes the cost at minimum
generation, with zero additional no-load charge. The cost variable
$f_{it}$ satisfies the perspective epigraph
\begin{equation}
 f_{it}\ge a_{i\ell}p_{it}+b_{i\ell}u_{it},\qquad
 f_{it}\ge0,\quad \ell=1,\ldots,5.
 \label{eq:thermal-cost}
\end{equation}
The slopes are nondecreasing, and the physical on-state costs are
nonnegative. Similarly, storage generating cost $F_s^S(g)$ has five
convex segments beginning at zero output, with $F_s^S(0)=0$. Its
epigraph variable $h_{st}$ satisfies
\begin{equation}
 h_{st}\ge a^S_{s\ell}g_{st}+b^S_{s\ell}d_{st},\qquad
 h_{st}\ge0,\quad \ell=1,\ldots,5.
 \label{eq:storage-cost}
\end{equation}
The objective is
\begin{equation}
 \begin{aligned}
 \min C(x)={}&\sum_{t\in\mathcal T}\sum_{i\in\mathcal G}
 (C_i^{SU}v_{it}+f_{it})\\
 &+\sum_{t\in\mathcal T}\sum_{s\in\mathcal S}
 (C_s^{ch}c_{st}+h_{st}),
 \end{aligned}
 \label{eq:objective}
\end{equation}
where $C_i^{SU}$ is the startup cost and $C_s^{ch}$ is the
pumping offer, which may be negative. All costs in~\eqref{eq:objective}
are quoted per period and enter the objective directly. Shutdown
cost is zero. For $u_{it}=p_{it}=0$, the minimum epigraph value is
zero. For an online unit, minimizing $f_{it}$ recovers the full
convex offer. The same argument applies to $h_{st}$ in generating
mode. Both epigraphs use continuous variables for segment costs.
Equivalently, the storage model can substitute
$g_{st}=q_{st}+P_s^{pump}c_{st}$ into~\eqref{eq:storage-cost}.

The algorithm can rank or dispatch candidates with approximate costs.
It evaluates each resulting schedule from its startup events and the
original offers.

\subsection{Thermal Operating Constraints}

Thermal output limits and commitment transitions are
\begin{align}
 \underline P_i u_{it}&\le p_{it}\le\overline P_i u_{it},
 \label{eq:thermal-output}\\
 u_{it}-u_{i,t-1}&=v_{it}-w_{it}.
 \label{eq:thermal-transition}
\end{align}
Minimum on/off durations, measured in periods, are denoted by
$\tau_i^{on}$ and $\tau_i^{off}$. The rolling-window constraints are
\begin{equation}
 \begin{aligned}
 \sum_{a=\max(1,t-\tau_i^{on}+1)}^t v_{ia}&\le u_{it},\\
 \sum_{a=\max(1,t-\tau_i^{off}+1)}^t w_{ia}&\le1-u_{it}.
 \end{aligned}
 \label{eq:thermal-duration}
\end{equation}
For binary $u$, the first rolling sum forces $v_{it}=0$ when
$u_{it}=0$, and the second forces $w_{it}=0$ when $u_{it}=1$.
Equation~\eqref{eq:thermal-transition} then fixes the other indicator
at zero or one. Thus only the thermal commitment states require
binary declarations.

Let $RU_i$ and $RD_i$ be the permitted output changes per period.
For $t\ge2$,
\begin{equation}
 \begin{aligned}
 p_{it}-p_{i,t-1}
 &\le RU_i u_{it}+(\overline P_i-RU_i)v_{it},\\
 p_{i,t-1}-p_{it}
 &\le RD_i u_{i,t-1}+(\overline P_i-RD_i)w_{it}.
 \end{aligned}
 \label{eq:thermal-ramp}
\end{equation}
Ordinary ramp limits apply to consecutive online periods. A unit
can start or shut down within one period over its full output range.

The initial status $u_{i0}$, output $p_{i0}$, and elapsed duration
$A_{i0}$ of that status are given. Define the remaining initial lock as
\begin{equation}
 \begin{aligned}
 \tau_i^0&=u_{i0}\tau_i^{on}+(1-u_{i0})\tau_i^{off},\\
 r_i&=\min\{T,\max(0,\tau_i^0-A_{i0})\}.
 \end{aligned}
 \label{eq:initial-lock}
\end{equation}
We impose $u_{it}=u_{i0}$ for $t\le r_i$. The first-period transition
satisfies~\eqref{eq:thermal-transition}, with
\begin{equation}
 \begin{aligned}
 v_{i1}&\le1-u_{i0},\qquad w_{i1}\le u_{i0},\\
 p_{i1}-p_{i0}
 &\le RU_i u_{i1}+(\overline P_i-RU_i)v_{i1},\\
 p_{i0}-p_{i1}&\le RD_i+(p_{i0}-RD_i)w_{i1}.
 \end{aligned}
 \label{eq:initial-ramp}
\end{equation}
We retain the initial down-ramp row in~\eqref{eq:initial-ramp}
in the continuous relaxation because its coefficient on $w_{i1}$
affects the feasible region for fractional states. The terminal
thermal status is free. A transition near the end of the horizon
imposes its minimum duration through period $T$, with any remaining
periods falling outside the model. Candidate checks and device
dynamic programs use the same convention.

\subsection{Pumped-Storage Modes and Energy}

Each storage unit pumps at fixed power $P_s^{pump}$ and generates over
$[\underline P_s^{gen},\overline P_s^{gen}]$ when in generation mode:
\begin{equation}
 \begin{aligned}
 q_{st}&=g_{st}-P_s^{pump}c_{st},\\
 \underline P_s^{gen}d_{st}&\le g_{st}\le\overline P_s^{gen}d_{st}.
 \end{aligned}
 \label{eq:storage-power}
\end{equation}
The three admissible operating modes are pumping, idle, and generating.
Mutual exclusivity and the required idle period between opposite modes
are imposed by
\begin{equation}
 \begin{aligned}
 c_{st}+d_{st}&\le1,\\
 c_{st}+d_{s,t-1}&\le1,\qquad t\ge2,\\
 d_{st}+c_{s,t-1}&\le1,\qquad t\ge2.
 \end{aligned}
 \label{eq:storage-mode}
\end{equation}
The initial mode is idle, so $c_{s0}=d_{s0}=0$.

Let $\tau_s^{ch}$ and $\tau_s^{dis}$ be the minimum pumping and
generating durations. For each $x\in\{c,d\}$, introduce
$a^x_{st}\in[0,1]$ and set $\tau_s^x$ to the corresponding duration.
Then
\begin{equation}
 \begin{aligned}
 a^x_{st}&\ge x_{st}-x_{s,t-1},\\
 \sum_{a=\max(1,t-\tau_s^x+1)}^t a^x_{sa}&\le x_{st}.
 \end{aligned}
 \label{eq:storage-duration}
\end{equation}
The continuous mode-entry variables in~\eqref{eq:storage-duration}
enforce the minimum pumping and generating durations through $T$.
They carry zero entry cost. Storage starts idle with both modes
available in period one. The terminal mode is free.

The model assumes unit charging and discharging
efficiency. Energy constraints are therefore
\begin{equation}
 \begin{aligned}
 E_{st}&=E_{s,t-1}-\Delta t\,q_{st},\\
 0&\le E_{st}\le\overline E_s,\\
 E_{s0}&=E_s^{ini},\qquad E_{sT}=E_s^{term}.
 \end{aligned}
 \label{eq:storage-energy}
\end{equation}
The initial and terminal energies are specified separately.
Summing the energy balance gives
\begin{equation}
 \sum_t q_{st}=\frac{E_s^{ini}-E_s^{term}}{\Delta t}.
 \label{eq2:storage-total}
\end{equation}
When initial and terminal storage levels coincide,
the total pumped and generated energies coincide. The block
constructors in Section~\ref{sec:method} use this equality to size
each cycle and check inventory and mode durations throughout the
horizon.

\subsection{System Balance, Reserve, and Transmission Sections}

For demand $D_t$, power balance requires
\begin{equation}
 \sum_{i\in\mathcal G}p_{it}+\sum_{s\in\mathcal S}q_{st}=D_t.
 \label{eq:balance}
\end{equation}
Thermal upward capacity headroom must be at least ten percent of load.
In its direct physical form,
\begin{equation}
 \sum_i\bigl(\overline P_i u_{it}-p_{it}\bigr)\ge0.1D_t.
 \label{eq2:thermal-reserve}
\end{equation}
Using~\eqref{eq:balance}, this condition can be written equivalently as
\begin{equation}
 \sum_i\overline P_i u_{it}+\sum_s q_{st}\ge1.1D_t.
 \label{eq:reserve}
\end{equation}
Thermal units provide the reserve. Storage affects the capacity
requirement through its scheduled net injection.

For section $k$, $H_{ki}$ is its injection sensitivity to thermal unit
$i$, $O_{kt}$ is its fixed flow offset, and $\overline F_k$ is its limit.
The index $b(s)$ identifies the injection location shared by storage
unit $s$ and its mapped thermal unit. The section flow is
\begin{equation}
 \begin{aligned}
 f^K_{kt}&=\sum_iH_{ki}p_{it}+\sum_sH_{k,b(s)}q_{st}-O_{kt},\\
 |f^K_{kt}|&\le\overline F_k.
 \end{aligned}
 \label{eq:section}
\end{equation}
We sum the supplied branch sensitivities and offsets for each
monitored section. Sections can share branches or devices, so the
dispatch enforces their limits jointly.

\subsection{Discrete--Continuous Decomposition}

Collect the principal binary decisions in $z=(u,c,d)$ and the
continuous physical and epigraph variables in $y$. Let $\mathcal Z$
denote binary trajectories satisfying the initial-state and temporal
mode logic. For fixed $z$, let $\mathcal Y(z)$ denote the continuous
feasible set defined by the remaining constraints. The commitment
vector $u$ determines thermal startups, shutdowns, and startup
costs. The model can retain the auxiliary
indicators or reconstruct them from $u$. The resulting problem is
\begin{equation}
 C^\star=\min_{\substack{z\in\mathcal Z\\\mathcal Y(z)\ne\varnothing}}
              \;\min_{y\in\mathcal Y(z)} C(z,y).
 \label{eq2:decomposition}
\end{equation}
Before initial fixing, the model has $T(|\mathcal G|+2|\mathcal S|)$
binary variables. Fixing them leaves an LP with the original
epigraphs. If $\mathcal Y(z)=\varnothing$, the pattern is
undispatchable even when all individual mode sequences are valid.

Every verified pair $(z,y)$ gives an upper bound $U=C(z,y)$
on $C^\star$.

\subsection{Physical Couplings That Shape the Search}

A thermal startup increases available capacity but can force excess
generation when demand falls. For a proposed storage injection
$\widehat q$, define the residual thermal demand $\widetilde D_t$
and the required online thermal capacity $A_t$ by
\begin{equation}
 \begin{aligned}
 \widetilde D_t&=D_t-\sum_s\widehat q_{st},\\
 A_t&=\widetilde D_t+0.1D_t.
 \end{aligned}
 \label{eq2:residual-demand}
\end{equation}
Pumping raises both quantities. It creates room for minimum thermal
output at the expense of a higher capacity requirement. Discharging
has the opposite effect.

These period-by-period tests are necessary but insufficient. A unit
needed at the peak may have to stay online through a subsequent
low-load interval, and ramp limits may prevent the fleet from
following the change in residual demand. Even units with identical
output ranges can have opposite effects on a congested section
because their injection sensitivities differ.

\section{Physics-Guided Solution Construction}
\label{sec:method}

\subsection{Overall Framework}
\label{s3:framework}

Let $\mathcal D$ denote the system data and
$\vartheta=(\lambda,\rho,\mu,\xi)$ the prices from
Section~\ref{sec:bound}. For strategy parameters $\eta$, the
constructor proposes a thermal commitment and storage mode pattern
\begin{equation}
 \widehat z=(\widehat u,\widehat c,\widehat d)
 =\mathcal H(\mathcal D,\vartheta;\eta),
 \label{eq3:constructor}
\end{equation}
where $\eta$ specifies the capacity margin, unit-ranking weights,
startup headroom, and storage placement. Prices enter the unit
ranking. For each pattern that passes screening, the LP procedure
fixes the operating modes and solves for dispatch over the full
horizon. The sequential procedure also fixes the proposed storage
injections $\widehat q$ and assigns thermal outputs period by period
within ramp limits. It then repairs section overloads and improves
feasible output blocks.

\begin{figure*}[t]
\centering
\includegraphics[width=\textwidth]{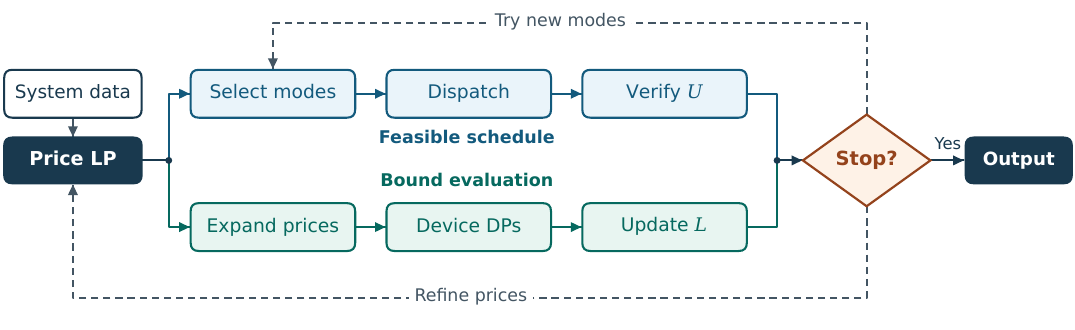}
\caption{The pricing LP guides both the search for a feasible cost $U$
and the evaluation of a lower bound $L$. Dashed arrows show the
choices before the gap target, time limit, or search limit is reached.}
\label{fig:framework}
\end{figure*}

Figure~\ref{fig:framework} shows how the cost of the best verified
schedule and the lower bound guide the next computation.
Table~\ref{tab3:families} summarizes the strategies for constructing
and improving schedules.

\begin{table*}[t]
\caption{Physical Difficulties and Associated Strategy Families}
\label{tab3:families}
\centering
\small
\begin{tabular}{>{\raggedright\arraybackslash}p{0.19\textwidth}>{\raggedright\arraybackslash}p{0.37\textwidth}>{\raggedright\arraybackslash}p{0.36\textwidth}}
\toprule
Physical difficulty & Construction or improvement mechanism & Effect on the search \\
\midrule
Peak capacity and valley output & Rank units by offers and prices,
adjust capacity margins, and trim redundant cold units. & Selects
thermal capacity with room for minimum output in low-load periods. \\
Limited storage headroom & Select peak windows, generate before
pumping when needed, and stagger refills. & Fits pumping blocks
within the reservoir limits and restores terminal inventory. \\
Initial output and timing & Use initial ramp envelopes, startup
look-ahead, temporary suppliers, and late shutdowns. & Times startups
to respect initial locks and limit overgeneration. \\
Uneven injections & Interleave startups by sensitivity, test
directional margins, and transfer power between units. & Guides
commitment and relieves section overloads. \\
Continuous dispatch & Solve a reduced fixed-mode LP or allocate
output by marginal cost over reachable intervals. & Supplies a
dispatch for evaluation at the full offer cost. \\
Residual dispatch cost & Apply constant increments to blocks,
group units by sensitivity, and cap the step at section limits. &
Reduces cost while preserving operating modes and storage injections. \\
Remaining quality gap & Vary candidate patterns, repair integer
states, or refine prices. & Directs computation toward a lower
feasible cost or a stronger bound. \\
\bottomrule
\end{tabular}
\end{table*}

\subsection{Storage and Capacity Coordination}
\label{s3:storage}

For the storage injections in~\eqref{eq2:residual-demand}, the
reserve constraint~\eqref{eq:reserve} requires online thermal
capacity of at least $A_t$. The combined minimum output of online
units cannot exceed $\widetilde D_t$.
The LP-based constructor initially selects a peak thermal capacity
and identifies contiguous intervals where it falls short of
$1.1D_t$. Storage blocks are placed around the most significant
shortfalls. The sequential constructor first proposes storage injections,
then selects thermal capacity to cover $\max_t A_t$ plus a trial
margin. Both procedures check the resulting capacity period by period.

\subsubsection{Energy-consistent mode blocks}
Fixed pumping power converts a charging duration of $n$ periods into
energy $n\Delta t P_s^{\mathrm{pump}}$. For the equal initial and
terminal inventories of the studied cases, the generated energy must
equal the pumped energy. If energy $W_s$ is assigned to a generating
block $\mathcal I_s$, a uniform trial injection for a block followed by another mode
within the horizon must satisfy
\begin{equation}
 |\mathcal I_s|\ge\tau_s^{\mathrm{dis}},\qquad
 \underline P_s^{\mathrm{gen}}\le
 \frac{W_s}{\Delta t|\mathcal I_s|}
 \le\overline P_s^{\mathrm{gen}}.
 \label{eq:storage-block}
\end{equation}
The principal block family pumps early, generates near a capacity
peak, and pumps again near the horizon end when needed to restore
inventory. Opposite modes are separated by an idle period. Initial
reservoir headroom bounds the early pumping duration, and the minimum
mode durations limit how these blocks can be shortened or shifted.

The LP-based construction distinguishes storage that can accommodate
a complete early pumping block from storage with less available
headroom. It can allocate the former to a principal peak and the latter
to a shorter secondary peak or an additional generating pulse.
Blocks are extended where necessary to satisfy minimum duration,
and proposals with incompatible energy or horizon boundaries are
discarded. Storage location also enters the selection priority when
its injection can relieve a stressed section.

The sequential construction evaluates contiguous generating windows
directly. Let $R_t$ be the residual capacity requirement after previously
placed storage, and choose a trial shaving level $h$. For a uniform
generation level $q$ in a candidate window $\mathcal I$, its score is
\begin{equation}
 S(\mathcal I,q)=\sum_{t\in\mathcal I}
 \left(e_t^2-[e_t-q]_+^2\right),\qquad
 e_t=[R_t-h]_+,
 \label{eq3:shaving-score}
\end{equation}
where $[a]_+=\max\{a,0\}$. A scalar search selects $h$ from the
available storage energy and a trial utilization level. Feasible
window lengths respect~\eqref{eq:storage-block} and the adjacent
pumping blocks. The quadratic score gives greater weight to larger
residual peaks. Varying the device order changes which unit has
first access to the most favorable window.

\subsubsection{Headroom recovery and intra-block shaping}
Some reservoirs cannot initially accommodate even the shortest
pumping block. An optional family first generates to release
headroom, inserts an idle period, and then pumps before the main
peak. The preliminary cycle is retained only when its energy and
duration conditions are consistent with the subsequent block pattern.
Other variants stagger late refill or move the early pumping start,
altering both the thermal ramp trajectory and section loading.

For an established generating block, energy can be moved from a
low-requirement period $a$ to a high-requirement period $b$ through
$\widehat q_{sa}\leftarrow\widehat q_{sa}-\delta$ and
$\widehat q_{sb}\leftarrow\widehat q_{sb}+\delta$.
The transfer is limited by both generating-output margins and half
the residual-requirement difference. It preserves block energy and
modes while flattening the remaining capacity requirement. The
constructor then checks the full inventory trajectory against
\eqref{eq:storage-energy}.

\subsection{Temporal and Section-Guided Commitment Construction}
\label{s3:commitment}

\subsubsection{Economic selection with spatial information}
A basic priority amortizes startup cost over $N_a$ periods:
\begin{equation}
 r_i^{\mathrm{av}}=
 \frac{F_i(\overline P_i)+C_i^{\mathrm{SU}}/N_a}
      {\overline P_i}.
 \label{eq:average-rank}
\end{equation}
Both procedures start with the units online at $t=0$. The LP-based constructor
screens cold units for eligibility before the required peak, whereas
the sequential constructor checks the residual minimum-down requirement
when assigning each actual startup. Units are added by priority until
the trial capacity target is covered. A provisional peak allocation
proportional to maximum output identifies stressed sections; a
directional sensitivity adjustment then favors injections that
relieve the estimated flow. A second selection pass can respond to
this feedback. When aggregate LP availability information is present,
another variant removes an expensive, weakly supported cold unit if
the trial capacity test remains satisfied.

The sequential constructor also uses the economic opportunity indicated
by the prices. For a selected representative section $k^\dagger$, let
$\widetilde\pi_{it}=\lambda_t+H_{k^\dagger i}\mu_{k^\dagger t}$;
without such a section, use $\widetilde\pi_{it}=\lambda_t$. Define
\begin{align}
 B_i={}&\sum_t\max\biggl\{0,\rho_t\overline P_i
 -\min_{p\in[\underline P_i,\overline P_i]}
       [F_i(p)-\widetilde\pi_{it}p]\biggr\},\nonumber\\
 r_i^{\mathrm{pr}}={}&
 \frac{C_i^{\mathrm{SU}}-B_i}{T\overline P_i}.
 \label{eq:price-rank}
\end{align}
The score approximates startup-cost recovery under favorable
energy and reserve prices. Candidate families vary a mixture of
$r_i^{\mathrm{av}}$ and $r_i^{\mathrm{pr}}$, together with directional
congestion penalties. The ranking proposes a thermal set, which
can be trimmed by removing expensive cold units while maintaining
the trial capacity target. The next step schedules each startup
under the temporal constraints.

\subsubsection{Startup timing and minimum generation}
Before any later shutdown, an initially online unit has the
downward-reachable lower envelope
\begin{equation}
 \underline p_{it}^{\mathrm{env}}
 =\max\{\underline P_i,p_{i0}-tRD_i\}.
 \label{eq:initial-envelope}
\end{equation}
An already started unit contributes at least $\underline P_i$.
Let $\mathcal R$ be the units already admitted to the startup plan
and $\mathcal W_t$ a short look-ahead window. Their remaining room is
estimated by
\begin{equation}
 M_t=\min_{\tau\in\mathcal W_t}
 \left(\widetilde D_\tau-\sum_{i\in\mathcal R}
       \underline p_{i\tau}^{\mathrm{env}}\right)
       -h_{\mathrm{on}}\max_\tau D_\tau.
 \label{eq3:startup-room}
\end{equation}
Here $h_{\mathrm{on}}$ is a trial headroom fraction. The implemented
windows contain up to ten periods in the LP-based constructor and
nine in the sequential constructor. Eligible cold units are ordered
using their minimum-output cost and congestion preferences; a unit
can enter when its minimum output fits within the available room.
The sequential constructor can relax the discretionary margin when the
current capacity is otherwise insufficient. A small-system variant
also compares the net-load change with the aggregate downward-ramp
capability of online units.

A large minimum-output startup may require replacing a temporary
supplier. The bridge construction turns off such a supplier when the
larger unit starts and permits its later return only after its
minimum-down interval. An optional single-storage enhancement advances
the larger startup into a pumping block and uses peak generation to
replace another costly startup. The constructor screens the revised
patterns again on the applicable small systems.

\subsubsection{Section-aware ordering and retirement}
For a representative tight section, the sequential constructor can
interleave cold startups from opposite sensitivity groups. Its
current minimum-output flow imbalance determines the next group.
An additional look-ahead test uses extreme injection sensitivities to bound
the section-flow range of the residual demand and rejects a startup that
would consume too much directional room.

The directional screen can be expressed using an output floor
$\ell_{i\tau}^{P}$ for already scheduled units at a look-ahead
period $\tau$. For the selected section, define
\begin{equation}
 \begin{aligned}
 R_\tau^P&=\widetilde D_\tau-\sum_i\ell_{i\tau}^{P},\\
 f_\tau^{P}&=\sum_iH_{k^\dagger i}\ell_{i\tau}^{P}
      +\sum_sH_{k^\dagger,b(s)}\widehat q_{s\tau}-O_{k^\dagger\tau},\\
 h_{\min}&=\min_iH_{k^\dagger i},\qquad
 h_{\max}=\max_iH_{k^\dagger i}.
 \end{aligned}
 \label{eq3:direction-floor}
\end{equation}
When $R_\tau^P\ge0$, allowing the remaining demand to use either
extreme sensitivity gives an outer flow interval. Its compatibility
with the section limit is described by the two directional margins
\begin{equation}
 \begin{aligned}
 S_\tau^+&=\overline F_{k^\dagger}-f_\tau^P-h_{\min}R_\tau^P,\\
 S_\tau^-&=\overline F_{k^\dagger}+f_\tau^P+h_{\max}R_\tau^P.
 \end{aligned}
 \label{eq3:direction-room}
\end{equation}
Starting a cold unit $i$ at minimum output consumes
$(H_{k^\dagger i}-h_{\min})\underline P_i$ from the positive
margin and $(h_{\max}-H_{k^\dagger i})\underline P_i$ from the
negative margin. The guarded constructor requires each affected
margin to cover this consumption and a trial safety allowance
throughout its look-ahead window. At zero allowance the test
uses an outer interval that relaxes individual upward margins and
the other section limits. A positive allowance narrows the set of
admitted startups.

On declining load, eligible units with expensive minimum output are
considered for retirement, with an optional preference for reducing
the prevailing congesting injection. The sequential procedure can also
advance a late shutdown when the downward-ramp floor causes
overgeneration. Initial locks and minimum on-times restrict these
choices. After any shutdown adjustments, the dispatch procedure
checks reserve adequacy and all monitored section limits.

\subsubsection{Pattern screening}
Before LP dispatch, thermal transitions and residual initial locks
are checked explicitly. Storage must satisfy mode exclusivity,
minimum durations, and the idle interval between opposite modes.
Its reachable energy interval is propagated as
\begin{align}
 E_{st}^{-}&=\max\{0,E_{s,t-1}^{-}
 +\Delta t(P_s^{\mathrm{pump}}\widehat c_{st}
 -\overline P_s^{\mathrm{gen}}\widehat d_{st})\},\nonumber\\
 E_{st}^{+}&=\min\{\overline E_s,E_{s,t-1}^{+}
 +\Delta t(P_s^{\mathrm{pump}}\widehat c_{st}
 -\underline P_s^{\mathrm{gen}}\widehat d_{st})\}.
 \label{eq:storage-reachability}
\end{align}
Initially, both endpoints equal $E_s^{\mathrm{ini}}$. An empty
interval or a terminal target outside the final interval rejects
the pattern. Aggregate minimum injection must not exceed demand,
and aggregate maximum injection under the proposed modes must
support the capacity requirement. Passing these necessary tests
admits the pattern to joint dispatch.

\subsection{Continuous Dispatch and Feasible Block Improvement}
\label{s3:dispatch}

\subsubsection{Full-horizon LP with fixed modes}
Fixing $(u,c,d)$ determines the thermal transition indicators and
leaves a continuous dispatch problem over all $T$ periods. Thermal
output and ramp constraints, storage power and energy, system
balance, reserve, and sections are retained. Fixed outputs are
substituted into the constraint right-hand sides. Storage energy
can be eliminated using
\begin{equation}
 E_{st}=E_s^{\mathrm{ini}}
       -\Delta t\sum_{\tau=1}^{t}q_{s\tau}.
 \label{eq:cumulative-storage}
\end{equation}
Within a fixed pumping, generating, or idle block, energy is monotone
or constant. Energy bounds at block endpoints therefore imply the
interior bounds; the prescribed terminal equality is retained.

Additional row elimination uses provable outer envelopes. For each
period, extremal section injections are computed over output boxes
and the balance equality. If this larger domain already satisfies
one side of a section limit, that side is redundant in the dispatch
LP. Ramping and energy constraints only reduce the domain. Likewise,
a reserve row is unnecessary when the fixed thermal capacity already
satisfies the requirement and storage is inactive.

The initial thermal objective can merge adjacent offer segments into
secants. Larger candidates begin with two or three pieces and may be
refined to all five; small candidates begin with five. Storage
generation, however, uses the average-offer coefficient
\begin{equation}
 \bar a_s^{S}=
 \frac{F_s^S(\overline P_s^{\mathrm{gen}})}
      {\overline P_s^{\mathrm{gen}}}.
 \label{eq3:storage-proxy}
\end{equation}
This storage approximation remains in the LP at all thermal
resolutions. To improve scaling, one can subtract
$m\sum_t(\sum_i p_{it}+\sum_s q_{st})$ from the objective.
Balance makes this a constant shift of $-m\sum_tD_t$.
After dispatch, the algorithm verifies the trajectory and evaluates
its cost using the complete offers in~\eqref{eq:objective}.

\subsubsection{Sequential dispatch and section-flow repair}
The alternative path fixes the constructed storage injections and
dispatches thermal units sequentially. For consecutive online
periods, the reachable interval is
\begin{equation}
 \begin{aligned}
 p_{it}^{-}&=\max\{\underline P_i,p_{i,t-1}-RD_i\},\\
 p_{it}^{+}&=\min\{\overline P_i,p_{i,t-1}+RU_i\}.
 \end{aligned}
 \label{eq:reachable-output}
\end{equation}
At startup it is $[\underline P_i,\overline P_i]$, consistently
with the transition model; offline output is zero. The initial
period uses the given initial status and output. Starting at the
lower endpoints, the algorithm fills the residual net load in
ascending order of the original thermal marginal offer segments,
truncated to these intervals. Selected policies blend this allocation
with a proportional allocation of available headroom near the
horizon edges. Both allocations have the required total injection
and obey the same intervals. An applicable late-retirement adjustment
can resolve excessive aggregate minimum output; otherwise this
conflict causes rejection. Insufficient maximum output directly
rejects the candidate.

For an overloaded section, set
$\sigma=\operatorname{sign}(f^K_{kt})$. Choose a reducing unit $i$
and an increasing unit $j$ such that
$\gamma_{kij}=\sigma(H_{ki}-H_{kj})>0$. The equal-power transfer
\begin{align}
 \delta=\min\biggl\{&p_{it}-p_{it}^{-},p_{jt}^{+}-p_{jt},
       \frac{|f^K_{kt}|-\overline F_k}{\gamma_{kij}}\biggr\},\nonumber\\
 p_{it}&\leftarrow p_{it}-\delta,\qquad
 p_{jt}\leftarrow p_{jt}+\delta
 \label{eq:section-transfer}
\end{align}
reduces the selected overload while preserving balance and both
current reachable intervals. Directional sensitivities determine
the main ordering, with an economic tie-breaker. Because repairing
one section may affect another, the implementation scans all
sections repeatedly within a finite repair budget. Subsequent
periods start from the repaired output. The procedure then checks
the complete trajectory.

\subsubsection{Constant-increment block allocation}
A feasible trajectory from sequential dispatch can be improved while keeping all
operating modes and storage injections fixed. Consider
$\mathcal B=\{a,\ldots,b\}$ and the thermal units
$\mathcal G_{\mathcal B}$ online throughout that block. Give unit
$i$ the same increment $\delta_i$ in every period of $\mathcal B$;
all other output changes are zero. The output-limit interval is
\begin{equation}
 \begin{aligned}
 L_i^{out}&=\max_{t\in\mathcal B}(\underline P_i-p_{it}),\\
 U_i^{out}&=\min_{t\in\mathcal B}(\overline P_i-p_{it}).
 \end{aligned}
 \label{eq3:block-output}
\end{equation}
Intersect this interval with the applicable boundary-ramp limits to obtain
$\underline\delta_i\le\delta_i\le\overline\delta_i$. For online
neighbors at both boundaries, the latter restrictions are
\begin{align}
 p_{i,a-1}-p_{ia}-RD_i&\le\delta_i
 \le p_{i,a-1}-p_{ia}+RU_i,\nonumber\\
 p_{i,b+1}-p_{ib}-RU_i&\le\delta_i
 \le p_{i,b+1}-p_{ib}+RD_i.
 \label{eq:block-boundaries}
\end{align}
The left inequality pair applies when $a>1$ and $u_{i,a-1}=1$,
or when $a=1$ and $u_{i0}=1$ using the initial output. The right
pair applies only when $b<T$ and $u_{i,b+1}=1$. A missing boundary
or an adjacent offline period imposes no additional ordinary
online-ramp restriction beyond the output and transition limits.
The same increment cancels from every internal ramp difference.

Ignoring sections initially, compute a direction by the convex
resource-allocation problem
\begin{equation}
 \begin{aligned}
 \min_{\delta}\quad&\sum_{i\in\mathcal G_{\mathcal B}}
                   \sum_{t\in\mathcal B}F_i(p_{it}+\delta_i),\\
 \text{s.t.}\quad&\sum_i\delta_i=0,\qquad
       \underline\delta_i\le\delta_i\le\overline\delta_i.
 \end{aligned}
 \label{eq:block-allocation}
\end{equation}
Each unit's block cost is convex piecewise linear. Combining the
shifted offer breakpoints over the block produces its marginal
segments; sorting these segments solves the allocation by increasing
marginal cost. A restricted variant enforces zero net change in
each group of identical sensitivities to the representative section.
Such a direction leaves that section's flow unchanged, permitting
useful movement when it is binding. A global allocation can follow.

Let $d_k=\sum_iH_{ki}\delta_i$. All original section limits are
protected by the step
\begin{equation}
 \alpha_{\max}=\min\left\{1,
 \min_{\substack{k\in\mathcal K,\ t\in\mathcal B\\d_k\ne0}}
 \frac{\overline F_k-\operatorname{sign}(d_k)f^K_{kt}}{|d_k|}
 \right\},
 \label{eq:block-step}
\end{equation}
with an empty inner minimum equal to $+\infty$. Replace
$p_{it}$ by $p_{it}+\alpha\delta_i$ inside the block, where
$0\le\alpha\le\alpha_{\max}$.

\begin{proposition}[Feasible and nonincreasing block improvement]
\label{prop3:block}
Suppose the starting physical trajectory is feasible and the offers
are convex. In exact arithmetic, a minimizer of
\eqref{eq:block-allocation}, or its sensitivity-group variant, combined
with any $0\le\alpha\le\alpha_{\max}$ preserves feasibility and
does not increase the original operating cost.
\end{proposition}
\begin{proof}
Feasibility of the starting trajectory implies that zero belongs
to every increment interval. Both zero and the computed direction
therefore satisfy the output and boundary-ramp restrictions, and
every scaled direction with $\alpha\in[0,1]$ satisfies them by
convexity. Internal ramps are unchanged because the identical
increment appears in both adjacent outputs. The zero-sum condition
preserves balance in every block period. Fixed commitments and
storage injections preserve reserve, all discrete constraints, and
the entire storage trajectory. For a section with $d_k>0$, its
upper inequality restricts the step to
$(\overline F_k-f^K_{kt})/d_k$; with $d_k<0$, its lower inequality
restricts the step to $(\overline F_k+f^K_{kt})/(-d_k)$.
Equation~\eqref{eq:block-step} imposes all these restrictions.

Let $\Phi(\delta)$ be the objective of
\eqref{eq:block-allocation}. Since zero is feasible, exact
minimization gives $\Phi(\delta)\le\Phi(0)$. Convexity then gives
$\Phi(\alpha\delta)\le(1-\alpha)\Phi(0)+\alpha\Phi(\delta)
\le\Phi(0)$. Startup and storage costs, and thermal costs outside
the block, are unchanged. Groupwise balance implies global balance,
so the same argument applies to the restricted variant.
\end{proof}

The algorithm scans overlapping blocks of different lengths in
alternating directions. Before accepting a move, it rechecks the
complete trajectory and recomputes the cost at the specified
numerical tolerances.

\subsection{Multiple Candidates and Budget Control}
\label{s3:control}

Initial candidates vary capacity margins, startup-cost amortization or
price mixtures, congestion weights, startup room, and pumping
placement. The LP-based path removes duplicate mode trajectories.
For small systems, the constructor can use load perturbations to
generate additional patterns. Dispatch and verification use the
original load. The sequential path combines deterministic initial
families with reproducible perturbations of startup order, storage
blocks, and retirement preferences. Its conditional extensions
include headroom-recovery cycles, directional startup protection,
and removal of redundant cold units.

The sequential search also applies block improvement to selected
candidates whose cost slightly exceeds the incumbent cost. It
replaces the incumbent when the improved candidate passes the
physical checks at a lower cost.

\subsubsection{Optional LP-guided integer repair}
When selected explicitly, or when the LP-based construction produces
no feasible schedule and time remains, an additional procedure solves
the full continuous relaxation and uses its fractional states to
guide an integer search. For a binary state $z_j$ and relaxation
value $\bar z_j$, the term
$(1-2\bar z_j)z_j$ favors proximity to that value. This affine
coefficient follows the relaxation-inducement term
in~\cite{ma2020rbns}. A proxy MIP combines these terms with scaled
startup costs and retains the physical constraints while omitting
offer epigraphs. Successive attempts release selected early, late,
and fractional states.
A single-storage variant can first search a thermal-only skeleton.
After an integer pattern is found, all binary states are fixed and
a full-cost continuous LP repairs its power allocation. The
verified repair can then update the incumbent.

Optional time-window MIPs use the incumbent as a warm start and
release selected thermal or storage states while fixing states and
powers outside the window. These neighborhoods explore discrete
changes, complementing the continuous improvement in
Proposition~\ref{prop3:block}. A final full MIP can use any
remaining budget.

\subsubsection{Choosing the next computation}
Method~A starts with LP dispatch for fleets of up to 120 thermal
units and sequential dispatch for larger fleets. For 11--120 units,
it switches to sequential dispatch if the target remains unmet and
more than 0.25~s remain. Method~B starts with sequential dispatch
regardless of fleet size. Both methods can strengthen the lower
bound on eligible small systems (Section~\ref{s4:small-systems}).

The LP procedure estimates the cost of another offer refinement
from the previous dispatch time. The sequential procedure alternates
among new patterns, block improvements, and bound evaluations.
A small spread in the costs of distinct candidates can end a search
stage in Algorithm~\ref{alg3:overall}. Only the gap test in
Section~\ref{s4:quality} determines whether the target has been met.

\begin{table}[t]
\centering
\begin{minipage}{0.98\columnwidth}
\small
\newcounter{pgalgorithm}
\refstepcounter{pgalgorithm}
\textbf{Algorithm \thepgalgorithm: Physics-guided solution construction}
\label{alg3:overall}\\[2pt]
\textbf{Input:} Physical data $\mathcal D$, budget $B$, target
$\varepsilon$, and selected search path.\\
\textbf{Output:} Best verified trajectory $x^{\mathrm{best}}$, its
cost $U$, eligible bound $L$, and termination status.
\begin{enumerate}
\item Set $U=+\infty$. Obtain prices $\vartheta$ and an eligible
original-horizon bound using Section~\ref{sec:bound}. Initialize
the candidate families for the selected search path.
\item While time remains and the gap test is unmet, select
parameters $\eta$ and construct
$\widehat z=\mathcal H(\mathcal D,\vartheta;\eta)$, with
$\widehat q$ when required. Screen the pattern and skip rejected
trials or duplicates on the LP path.
\item For LP dispatch, fix the modes, solve over the full horizon,
and refine offers as needed. For sequential dispatch, allocate
reachable outputs and repair flows with fixed storage injections.
\item Verify the physical constraints and recompute the original
cost. Update $(x^{\mathrm{best}},U)$ for a feasible improvement.
\item When enabled, improve a feasible incumbent or nearby candidate
by block allocation. Keep the better verified schedule.
\item Use the remaining time to try another pattern, repair integer
states if needed, refine prices, or strengthen the lower bound.
\item Stop when the target is met, the active search ends, or
time expires. Return the best available schedule, bounds, and
termination status.
\end{enumerate}
\end{minipage}
\end{table}

\section{Lower Bounds and Solution Quality Assessment}
\label{sec:bound}

We estimate prices on an aggregated LP and use them to evaluate
a Lagrangian lower bound $L$ on the original 96-period
problem~\cite{muckstadt1977,bard1988}. Two refinements for small
systems retain additional coupling between devices.

\subsection{Aggregated Models for Price Estimation}
\label{s4:pricing}

Partition $\mathcal T$ into contiguous cells $\mathcal B_j$ of length
$n_j$, and define cell-average demand $\bar D_j$ and section offsets
$\bar O_{kj}$. Starting from a coarse partition, a greedy procedure
selects the split giving the largest reduction in the within-cell
squared load deviation. For consecutive candidate parts with lengths
$n_1,n_2$ and demand sums $s_1,s_2$, the reduction is
\begin{equation}
 \Delta_{\mathrm{split}}
 =\frac{s_1^2}{n_1}+\frac{s_2^2}{n_2}
  -\frac{(s_1+s_2)^2}{n_1+n_2}.
 \label{lb:partition}
\end{equation}
This construction places additional time resolution where a constant
load approximation loses the most information.

The pricing LP has continuous commitment fractions
$0\le\bar u_{ij}\le1$, outputs $\bar p_{ij}$, and startup fractions
$\bar v_{ij}\ge\bar u_{ij}-\bar u_{i,j-1}$, with
$\bar u_{i0}=u_{i0}$. It retains the perspective offer epigraphs and
output bounds, and weights running costs by $n_j$. Each increase
in commitment fraction incurs a one-time startup cost. Detailed minimum-duration and ramp constraints are
omitted. Storage net injection is continuous over
$[-P_s^{pump},\overline P_s^{gen}]$; its approximate convex offer
combines the pumping-price line and generating-price segments.
Cell-boundary energy satisfies
\begin{equation}
 n_j\bar q_{sj}
 +\frac{\bar E_{sj}-\bar E_{s,j-1}}{\Delta t}=0,
 \label{lb:cell-energy}
\end{equation}
with prescribed initial and terminal values and intermediate energy
bounds. Balance, reserve, and section constraints use the cell data.
An optional reserve variant replaces the average demand in the reserve
row by the maximum demand within that cell.

For sequential dispatch, an additional reduction groups thermal units by
initial status, economic characteristics, and sensitivity to a selected
tight section. Compatible storage devices can also be grouped. Only
the selected section is then retained in the pricing model.
Temporal averaging, grouping, and peak reserve can change the
ordering of the aggregate and original optima. We therefore take
the multipliers from this LP and compute the bound on the
individual devices.

The implementation subtracts a common reference price $c_0$ times
total injection from the pricing objective to improve numerical
scaling. Power balance makes this a known objective shift. If
$\bar\lambda_j,\bar\rho_j,\bar\mu_{kj}$ are the resulting balance,
reserve, and signed section row duals, their ordinary expansion is
\begin{equation}
 \begin{aligned}
 \lambda_t&=c_0+\bar\lambda_j/n_j,\\
 \rho_t&=\max\{0,\bar\rho_j/n_j\},\qquad t\in\mathcal B_j,\\
 \mu_{kt}&=\bar\mu_{kj}/n_j.
 \end{aligned}
 \label{eq4:price-expansion}
\end{equation}
The energy-row dual in~\eqref{lb:cell-energy} is assigned directly to
each period of its cell, without division by $n_j$. For peak-reserve
pricing, the nonnegative, undivided reserve dual is placed only at a
peak-demand period of the cell. Omitted section multipliers are zero,
and grouped storage prices are mapped back to their constituent
devices. We evaluate each candidate price vector on the original
devices over all 96 periods and retain a finer pricing model when
it improves the bound.

\subsection{Lagrangian Bound on the Original Time Horizon}
\label{s4:lagrangian}

Let $C^\star$ be the optimal value of the physical model in
Section~\ref{sec:model}. Introduce unrestricted balance multipliers
$\lambda_t$, signed section multipliers $\mu_{kt}$, and storage-energy
multipliers $\xi_{st}$, together with reserve multipliers
$\rho_t\ge0$. The balance and reserve contributions are
\begin{equation}
 \begin{aligned}
 &\lambda_t\left(D_t-\sum_i p_{it}-\sum_s q_{st}\right),\\
 &\rho_t\left(1.1D_t-\sum_i\overline P_i u_{it}
                              -\sum_s q_{st}\right).
 \end{aligned}
 \label{lb:balance-reserve-terms}
\end{equation}
For a two-sided section constraint, use
\begin{equation}
 \begin{aligned}
 &\mu_{kt}\left(O_{kt}-\sum_iH_{ki}p_{it}
                        -\sum_sH_{k,b(s)}q_{st}\right)\\
 &\hspace{22mm}-|\mu_{kt}|\overline F_k.
 \end{aligned}
 \label{lb:section-term}
\end{equation}
Indeed, this expression equals
$-\mu_{kt}f^K_{kt}-|\mu_{kt}|\overline F_k$ and is nonpositive whenever
$|f^K_{kt}|\le\overline F_k$. Either sign of congestion is therefore
represented by one signed multiplier.

Storage energy conservation is dualized in power units:
\begin{equation}
 \xi_{st}\left(
 \frac{E_{s,t-1}-E_{st}}{\Delta t}-q_{st}\right).
 \label{lb:energy-term}
\end{equation}
Thermal ramp constraints are dropped. Each thermal device retains
output bounds, startup costs, its initial status and residual lock,
and minimum on/off durations. Each storage device retains its power
limits, three modes, minimum mode durations, and an idle period between
opposite modes. Energy variables retain their box bounds and fixed
endpoints but separate from mode decisions after dualization.

Collecting the injection coefficients defines the nodal price
\begin{equation}
 \pi_{it}=\lambda_t+\sum_kH_{ki}\mu_{kt}.
 \label{lb:nodal-price}
\end{equation}
For an online thermal unit, the reduced running cost is
\begin{equation}
 \ell_{it}=
 \min_{\underline P_i\le p\le\overline P_i}
       \{F_i(p)-\pi_{it}p\}-\rho_t\overline P_i.
 \label{lb:thermal-slot}
\end{equation}
The scalar minimum is attained at an allowed endpoint or offer
breakpoint and can be evaluated without a continuous optimizer. With
$\mathcal U_i$ denoting the retained thermal temporal constraints, let
\begin{equation}
 V_i^{\mathrm{th}}=
 \min_{(u_i,v_i,w_i)\in\mathcal U_i}
 \sum_t(\ell_{it}u_{it}+C_i^{SU}v_{it}).
 \label{lb:thermal-value}
\end{equation}

For storage, the net-injection price and mode costs are
\begin{equation}
 \begin{aligned}
 \nu_{st}&=\pi_{b(s),t}+\rho_t+\xi_{st},\\
 a_{st}&=C_s^{ch}+P_s^{pump}\nu_{st},\\
 b_{st}&=\min_{\underline P_s^{gen}\le g\le\overline P_s^{gen}}
                 \{F_s^S(g)-\nu_{st}g\}.
 \end{aligned}
 \label{lb:storage-slot}
\end{equation}
Pumping, idle, and generation have costs $a_{st}$, zero, and $b_{st}$,
respectively. Denote the minimum over admissible mode trajectories by
$V_s^{\mathrm{st}}$.

The energy terms telescope to
\begin{equation}
 \begin{aligned}
 &\sum_t\xi_{st}(E_{s,t-1}-E_{st})\\
 &\quad=E_s^{ini}\xi_{s1}-E_s^{term}\xi_{sT}
       +\sum_{t=1}^{T-1}
          (\xi_{s,t+1}-\xi_{st})E_{st}.
 \end{aligned}
 \label{eq4:energy-telescope}
\end{equation}
Minimizing each remaining $E_{st}\in[0,\overline E_s]$ independently
therefore gives the inventory contribution
\begin{equation}
 \begin{aligned}
 \Gamma_s(\xi)=\frac{1}{\Delta t}\biggl[&
 E_s^{ini}\xi_{s1}-E_s^{term}\xi_{sT}\\
 &+\overline E_s\sum_{t=1}^{T-1}
       \min\{0,\xi_{s,t+1}-\xi_{st}\}\biggr].
 \end{aligned}
 \label{lb:energy-support}
\end{equation}
The factor $1/\Delta t=4$ arises from expressing energy conservation in
power units. The offers remain in period costs.
The resulting lower-bound function is
\begin{equation}
 \begin{aligned}
 \mathcal L(\lambda,\rho,\mu,\xi)
 ={}&\sum_t(\lambda_t+1.1\rho_t)D_t\\
 &+\sum_{k,t}(\mu_{kt}O_{kt}-|\mu_{kt}|\overline F_k)\\
 &+\sum_i V_i^{\mathrm{th}}
   +\sum_s\bigl(V_s^{\mathrm{st}}+\Gamma_s(\xi)\bigr).
 \end{aligned}
 \label{eq:lower-bound}
\end{equation}

\begin{proposition}
\label{lb:validity}
For finite $\lambda,\mu,\xi$ and nonnegative $\rho$, exact evaluation
of~\eqref{eq:lower-bound} satisfies $\mathcal L\le C^\star$.
\end{proposition}
\begin{proof}
Every feasible physical trajectory belongs to the enlarged product
of retained device domains. Its balance and energy contributions
vanish, while its reserve and section contributions are nonpositive.
Consequently, its Lagrangian value is no greater than its physical
cost. Minimization over the enlarged domain separates into
\eqref{lb:thermal-value}, the storage mode minima, and
\eqref{lb:energy-support}, giving~\eqref{eq:lower-bound}. That minimum
cannot exceed the cost of any feasible trajectory, including an
optimal trajectory.
\end{proof}

Proposition~\ref{lb:validity} allows us to refine prices to seek a
larger bound as long as the reserve multipliers remain nonnegative.

\subsection{Dynamic Programs for Device Temporal Constraints}
\label{s4:device-dp}

The thermal and storage subproblems have short backward recursions.
All suffix values at $T+1$ are zero. Compulsory durations are truncated
at $T$, matching the finite-horizon convention in
Section~\ref{sec:model}.

For thermal unit $i$, let $O_i(t)$ and $N_i(t)$ be the minimum suffix
cost from period $t$ when the previous mode is, respectively, off or
on and its minimum duration has already been satisfied. Define
\begin{equation}
 \begin{aligned}
 \alpha_i(t)&=\min\{T+1,t+\tau_i^{on}\},\\
 \beta_i(t)&=\min\{T+1,t+\tau_i^{off}\}.
 \end{aligned}
 \label{eq4:thermal-successors}
\end{equation}
The recursion is
\begin{equation}
 \begin{aligned}
 O_i(t)=\min\biggl\{&O_i(t+1),\ C_i^{SU}
   +\sum_{j=t}^{\alpha_i(t)-1}\ell_{ij}
   +N_i(\alpha_i(t))\biggr\},\\
 N_i(t)=\min\bigl\{&\ell_{it}+N_i(t+1),\ O_i(\beta_i(t))\bigr\}.
 \end{aligned}
 \label{lb:thermal-dp}
\end{equation}
Remaining off consumes one zero-cost period. Starting consumes the
compulsory online interval and pays one startup cost. Remaining on
incurs the current reduced cost, whereas stopping consumes the
compulsory offline interval. These alternatives enumerate all legal
next decisions in the relaxed thermal problem.

For the residual initial lock $r_i$ defined in
\eqref{eq:initial-lock}, the complete device value is
\begin{equation}
 V_i^{\mathrm{th}}=
 \begin{cases}
 \displaystyle\sum_{t=1}^{r_i}\ell_{it}+N_i(r_i+1),&u_{i0}=1,\\
 O_i(r_i+1),&u_{i0}=0.
 \end{cases}
 \label{lb:thermal-initial}
\end{equation}
An empty sum is zero. When $r_i=T$, only the forced initial trajectory
is available. The relaxation drops thermal ramp limits in every
period, including the first.

For storage, let $I_s(t),P_s(t),G_s(t)$ be suffix values when the
previous mode is idle, pumping, or generating and any non-idle
minimum duration has been satisfied. With
$\alpha_s(t)=\min\{T+1,t+\tau_s^{ch}\}$ and
$\beta_s(t)=\min\{T+1,t+\tau_s^{dis}\}$, the recursion is
\begin{equation}
 \begin{aligned}
 P_s(t)&=\min\{a_{st}+P_s(t+1),I_s(t+1)\},\\
 G_s(t)&=\min\{b_{st}+G_s(t+1),I_s(t+1)\},\\
 I_s(t)&=\min\biggl\{I_s(t+1),\\
 &\qquad\sum_{j=t}^{\alpha_s(t)-1}a_{sj}+P_s(\alpha_s(t)),\\
 &\qquad\sum_{j=t}^{\beta_s(t)-1}b_{sj}+G_s(\beta_s(t))\biggr\}.
 \end{aligned}
 \label{lb:storage-dp}
\end{equation}
Choosing $I_s(t+1)$ from pumping or generation makes period $t$
idle; switching directly to the opposite mode is unavailable. Entry
from idle consumes the corresponding minimum-duration block. Since
the initial storage mode is idle, $V_s^{\mathrm{st}}=I_s(1)$.
Terminal mode values remain zero even if a truncated block reaches
the end of the horizon.

Prefix sums evaluate compulsory-block costs in constant time.
With five offer segments, total device-DP work is
$O((|\mathcal G|+|\mathcal S|)T)$ after nodal prices are assembled.
The recursions minimize the relaxed device costs exactly. Their
values enter the lower bound, while the associated prices guide
the construction of physically coupled schedules.

\subsection{Additional Relaxations for Small Systems}
\label{s4:small-systems}

Two optional bounds address small fleets for which discrete startup
and storage decisions may remain significant after device separation.
The procedure takes the maximum of the base bound and each
applicable additional bound.

\subsubsection{Disjunction over units used during the day}
Let $M$ contain all initially online thermal units and every initially
offline unit used at least once. Every feasible schedule belongs to
one such class. The class pays at least
\begin{equation}
 K(M)=\sum_{i\in M:\,u_{i0}=0}C_i^{SU}.
 \label{eq4:subset-starts}
\end{equation}
After this charge, allow free thermal switching and relax minimum
outputs and ramps. For each selected unit, add a strip of width
$\underline P_i$ and slope $F_i(\underline P_i)/\underline P_i$
to its five incremental offer strips. Sorting all strips by price
and permitting their independent use yields a thermal cost envelope
$\underline F_M(P)$. Every original production allocation has an
admissible strip allocation of the same cost; minimizing over the
larger strip set can only decrease cost.

For the single storage unit, retain its mode durations and use
$\underline F_M(D_t-q_t)$ plus the storage offer as the stage cost.
Dualize the terminal net-energy requirement with a scalar $\kappa$:
\begin{equation}
 \kappa\left(\sum_t q_t-
       \frac{E^{ini}-E^{term}}{\Delta t}\right).
 \label{eq4:scalar-energy-price}
\end{equation}
The expression vanishes for every physical energy trajectory.
Capacity tests, necessary pumping-section tests, and relaxed energy
reachability can eliminate impossible classes or modes. Other network
couplings and the detailed energy trajectory are relaxed.

Let $L_M(\kappa)$ be the resulting three-mode DP value, including
$K(M)$ and the constant in~\eqref{eq4:scalar-energy-price}. For a
finite set $\mathcal K_0$ of tested prices,
\begin{equation}
 L_{\mathrm{subset}}=
 \min_M\max_{\kappa\in\mathcal K_0}L_M(\kappa)
 \le C^\star.
 \label{lb:subset}
\end{equation}
The inner maximum improves a valid bound for one class. The outer
minimum is essential because the optimal physical schedule may belong
to any class. The implementation limits this enumeration to at most
twelve thermal units and one storage unit, and verifies the required
offer-width, capacity, and nonnegative-startup assumptions. Finite
penalties for prohibited modes and downward capping of large costs
can lower the relaxed cost while preserving every physical path.

\subsubsection{Online masks and an outer approximation of inventory}
A second relaxation retains the online-unit mask $M_t$ at each period,
the storage mode and dwell counter, and an inventory label. A transition
from $M_{t-1}$ to $M_t$ pays
\begin{equation}
 K(M_{t-1},M_t)=
 \sum_{i\in M_t\setminus M_{t-1}}C_i^{SU}.
 \label{eq4:mask-starts}
\end{equation}
Initial thermal locks and actual mask minimum/maximum outputs are
retained. Later thermal minimum-duration constraints are relaxed.
Aggregate ramp-interval tests and pumping-section extremal tests are
necessary conditions that relax the individual ramps and network
limits.
For generation, an admissible interval is
\begin{equation}
 \begin{aligned}
 \underline q_{tM}&=\max\left\{\underline P^{gen},
                  1.1D_t-\sum_{i\in M}\overline P_i\right\},\\
 \overline q_{tM}&=\min\left\{\overline P^{gen},
                  D_t-\sum_{i\in M}\underline P_i\right\}.
 \end{aligned}
 \label{eq4:mask-power}
\end{equation}
Small numerical outward tolerances are applied in the implementation.
The thermal stack preserves the selected units' minimum-output costs.
The priced generation-stage cost is minimized over the entire interval
in~\eqref{eq4:mask-power}, using its endpoints and thermal/storage cost
breakpoints. This same minimum is assigned to all admissible inventory
transitions, relaxing the association between an exact power and its
cost.

Write inventory in power-slot units as $e_t=E_t/\Delta t$, so that
$e_t=e_{t-1}-q_t$. For grid width $W=P^{pump}/m$, use labels
$z(e)=\lfloor e/W+1/2\rfloor$. Pumping changes the label exactly by
$m$. For generation in $[\underline q,\overline q]$, every continuous
transition is covered by the integer drop range
\begin{equation}
 z_{t-1}-z_t\in
 \left[\left\lfloor\frac{\underline q}{W}\right\rfloor,
       \left\lceil\frac{\overline q}{W}\right\rceil\right]
 \cap\mathbb Z.
 \label{eq4:inventory-envelope}
\end{equation}
The implemented endpoints are expanded further by numerical margins.
Each label thus covers an interval of continuous energies. Every
physical trajectory maps to a label path whose relaxed cost,
including the initial correction in~\eqref{eq4:scalar-energy-price},
is at most its physical cost. At the terminal period the target
energy label is required and the mode and dwell counter are free.

A backward suffix DP that omits energy and ramp restrictions gives
an optimistic completion cost. During the forward label search, a
state is pruned only if its accumulated relaxed cost plus this suffix
value exceeds a cutoff $C_{cut}$. Let $B_{term}$ be the minimum
remaining terminal cost after a complete pass, with $B_{term}=+\infty$
when none remains. The eligible threshold bound is
\begin{equation}
 L_{\mathrm{mask}}=\min\{C_{cut},B_{term}\}.
 \label{eq4:mask-cutoff}
\end{equation}
To see why, any physical solution cheaper than $C_{cut}$ has an
underpriced label path whose optimistic prefix-plus-suffix costs never
exceed that solution's cost; that path survives. If such a solution
exists, $B_{term}$ cannot exceed its cost. Otherwise $C_{cut}$ itself
is a lower bound. The algorithm updates the bound after a completed
pass and retains its previous value if interrupted.

This enhancement is restricted to at most ten thermal units and one
storage unit with equal initial and terminal energy, positive pumping
and minimum generating powers, supported integer mode durations, and
a bounded inventory-grid size. In particular, the sum of the two
minimum mode durations cannot exceed ten periods in the current
implementation. Grid widths and trial prices control the
computational effort and the strength of the relaxation.

\subsection{Quality Conditions and Coordination with Search}
\label{s4:quality}

We compute $U$ from the original five-segment offers. Eligible
lower bounds include the device and small-system bounds, the
optimum of the full continuous relaxation, and the global bound
from the unrestricted MIP, all under the original objective.
Fixing commitments or restricting the time window can yield
candidate schedules but cannot in general establish a global
lower bound.

The controller checks the source of each bound and its consistency
with $U$, retaining the strongest eligible bound in each refinement
sequence. For $0<L\le C^\star\le U<\infty$, define
\begin{equation}
 g=\frac{U-L}{L}.
 \label{eq:gap}
\end{equation}
\begin{samepage}
\begin{proposition}
\label{prop4:quality}
If $L$ is a valid positive lower bound and $U$ is a feasible cost, then
\begin{equation}
 0\le\frac{U-C^\star}{C^\star}
 \le\frac{U-L}{L}.
 \label{lb:gap-guarantee}
\end{equation}
In particular, $U<(1+\varepsilon)L$ implies relative suboptimality
strictly below $\varepsilon$.
\end{proposition}
\begin{proof}
Since $L\le C^\star$ and $U>0$, division gives
$U/C^\star\le U/L$. Subtracting one yields the upper inequality;
feasibility gives $U\ge C^\star$ and hence the lower inequality.
\end{proof}
\end{samepage}
For comparison, the gap normalized by the incumbent is
$(U-L)/U=g/(1+g)$. When $L\le0$, the absolute gap $U-L$ remains
available.

In finite precision, the stopping condition is
\begin{equation}
 U+\delta<(1+\varepsilon)L,
 \qquad 0<L\le U<\infty,
 \label{eq4:numerical-stop}
\end{equation}
with $\varepsilon=0.003$ and $\delta=0.05$ in objective units.
The feasible trajectory and eligible lower-bound checks must both
pass. The base bound uses extended-precision intermediates and is
reduced by $\max\{0.01,10^{-9}|\widehat{\mathcal L}|\}$. The optional
subset and mask bounds use separate downward margins.
The lower-bound and relative-gap guarantees hold in exact arithmetic.
The numerical margins and independent checks in
Section~\ref{sec:results} mitigate rounding errors without bounding
their total effect. Table~\ref{tab4:numerics} lists the acceptance
tolerances. Block updates preserve binary states, and the full-model
checker tests integrality explicitly.

\begin{table}[t]
\caption{Numerical Acceptance Used by the Implementation}
\label{tab4:numerics}
\centering\small
\begin{tabular}{@{}>{\raggedright\arraybackslash}p{0.48\columnwidth}>{\raggedright\arraybackslash}p{0.46\columnwidth}@{}}
\toprule
Quantity & Setting \\
\midrule
Solver feasibility tolerance & $10^{-8}$ \\
Full-model constraint, bound, and integer residual & At most $10^{-5}$ \\
Full-model objective discrepancy & Less than $10^{-3}$ \\
Sequential dispatch residual & At most $10^{-6}$ \\
Accepted block cost decrease & Greater than $10^{-5}$ \\
Outer relative target & $\varepsilon=0.003$ \\
Absolute stopping allowance & $\delta=0.05$ in cost units \\
\bottomrule
\end{tabular}
\end{table}

The MIP solver uses an internal relative-gap tolerance of
$2.5\times10^{-5}$ ($0.0025\%$). The controller applies
\eqref{eq4:numerical-stop} to the best verified schedule and
eligible bound. It uses the observed cost of price estimation and
the remaining time to decide whether to refine the pricing LP.

\section{Computational Results}
\label{sec:results}

\subsection{Systems and Experimental Protocol}
\label{sec:results_setup}

We tested Methods~A--C on eight systems (P01--P08).
In the three benchmarks (Table~\ref{tab:systems}), demand peaks in
period 45 of 96 and each reservoir ends the day at its initial level.

\begin{table}[t]
\centering
\caption{Benchmark Systems and Full Model Sizes}
\label{tab:systems}
\small
\begin{tabular*}{\columnwidth}{@{\extracolsep{\fill}}lrrr@{}}
\toprule
Quantity & P01 & P02 & P03\\
\midrule
Thermal units & 10 & 50 & 104\\
Pumped-storage units & 1 & 4 & 10\\
Monitored sections & 1 & 3 & 8\\
Monitored branches & 1 & 10 & 29\\
Peak demand (MW) & 1,425.88 & 7,152.62 & 13,446.00\\
Thermal capacity (MW) & 1,658 & 8,317 & 16,606\\
Storage capacity (MWh) & 595 & 2,844 & 7,010\\
\midrule
Rows & 13,246 & 63,832 & 135,148\\
Columns & 5,472 & 26,688 & 56,640\\
Binary variables & 1,152 & 5,568 & 11,904\\
\bottomrule
\end{tabular*}
\end{table}

All experiments ran on an Intel Core Ultra 5 225 under Windows 11.
We limited the commercial solver and the thermal-DP loop to one
thread each, overriding the optional four-thread setting for fleets
of at least 40 units.

Methods~A and~B use the same solver to estimate prices but differ
in their initial dispatch procedure (Section~\ref{s3:control}).
Method~C applies that solver to the full mixed-integer model in
Section~\ref{sec:model}.

We ran each distinct procedure three times per system in separate
processes, rotating the execution order. The nominal 10-s budget
starts before data input. Wall time spans process launch through
exit, including construction, verification, solver termination, and
output. We record the first feasible time internally when a schedule
passes the physical checks.

\begin{table*}[t]
\centering
\caption{Cold-Start Results for the Three Benchmark Systems With a Nominal 10-s Budget}
\label{tab:main-results}
\small
\begin{tabular*}{\textwidth}{@{\extracolsep{\fill}}llcrrrrrr@{}}
\toprule
System & Method & Target & First (s) & Wall (s) [min, max] & $U$ (CNY) & $L$ (CNY) & $100g$ (\%) & $d_R$ (\%)\\
\midrule
P01 & A & 3/3 & 0.040 & 0.324 [0.323, 0.381] & 2,570,301.96 & 2,562,919.75 & 0.28804 & $+0.18180$\\
    & B & 0/3 & \multicolumn{1}{c}{n/a} & 0.489 [0.481, 0.510] & \multicolumn{4}{l}{No feasible schedule returned}\\
    & C & 0/3 & \multicolumn{1}{c}{n/a} & 10.039 [10.025, 10.039] & \multicolumn{4}{l}{Time limit, no incumbent}\\
\addlinespace[2pt]
P02 & A & 3/3 & 0.353 & 0.391 [0.381, 0.397] & 12,598,440.61 & 12,564,653.85 & 0.26890 & $+0.03845$\\
    & B & 3/3 & 0.064 & 0.267 [0.262, 0.380] & 12,601,849.33 & 12,567,974.01 & 0.26954 & $+0.06551$\\
    & C & 0/3 & \multicolumn{1}{c}{n/a} & 10.330 [10.139, 10.363] & \multicolumn{4}{l}{Time limit, no incumbent}\\
\addlinespace[2pt]
P03 & A & 3/3 & 0.318 & 0.360 [0.354, 0.532] & 30,266,142.88 & 30,184,885.64 & 0.26920 & $+0.14972$\\
     & B & 0/3 & \multicolumn{1}{c}{n/a} & 6.180 [6.123, 6.396] & \multicolumn{4}{l}{No feasible schedule returned}\\
     & C & 0/3 & \multicolumn{1}{c}{n/a} & 10.555 [10.518, 10.592] & \multicolumn{4}{l}{Time limit, no incumbent}\\
\bottomrule
\end{tabular*}
\par\smallskip
\begin{minipage}{\textwidth}\footnotesize
Target counts runs satisfying~\eqref{eq4:numerical-stop}. First and Wall
give median times to the first feasible schedule and process exit.
All three repetitions of each successful configuration gave the same
cost and bound to the precision shown.
\end{minipage}
\end{table*}

After each run, we reconstructed startups, dispatch, inventories,
reserve, and section flows from the saved states and powers and
recomputed cost using~\eqref{eq:objective}. A forward DP with
explicit duration counters evaluated the base bound at the saved
prices. We report $100g$ in percent and apply
\eqref{eq4:numerical-stop} with $\delta=0.05$~CNY.

For P01--P03, we also report $d_R=100(U-R)/R$, the signed percentage
difference from the cost $R$ of the supplied feasible schedule.
The three reference costs, computed offline, were 2,565,637.59,
12,593,598.93, and 30,220,895.68~CNY. These values play no role
in the stopping test.

\subsection{Feasibility, Computation Time, and Cost}
\label{sec:results_main}

Method~A met the target in all nine benchmark runs, the longest
taking 0.532~s (Table~\ref{tab:main-results}). On P02 and P03,
the first pattern admitted a feasible LP dispatch that met the
target when priced at the original offers. With operating modes
fixed and at most two thermal offer segments in the search, the
P03 LP had 10,792 rows and 10,591 columns. The final cost exceeded
the reference by 0.14972\%, with a computed gap of 0.26920\%.

On P02, Method~B met the target in all three runs, saving 0.124~s
in median wall time relative to Method~A at an additional cost of
3,408.72~CNY. It exhausted the search without a feasible schedule
on P01 and P03. In each P01 run, 120 of 146 trials failed the
first-period capacity and reserve test. In each P03 run, 138 of
146 trials failed section-flow repair, including 115 in the first
two periods. Method~C timed out without an incumbent in all nine
benchmark runs.

\subsection{How the Quality Target Was Reached}
\label{sec:results_bounds}

Table~\ref{tab:gap-paths} separates two ways to reduce $g$. On P01,
two distinct patterns had costs only 0.04265\% apart. Yet the
device DP alone left a 1.37423\% upper bound on relative
suboptimality. Retaining the set of units used during the day
raised $L$ by 4,636.82~CNY. Retaining online masks and inventory
labels then raised it by another 22,824.03~CNY, enough to meet
the target with the original dispatch. Replaying the mask calculation
with the looser cutoff $U+1$ gave 2,563,009.51~CNY.

\begin{table}[t]
\centering
\caption{Changes in the Quality Bound Within a Run}
\label{tab:gap-paths}
\small
\begin{tabular*}{\columnwidth}{@{\extracolsep{\fill}}lrr@{}}
\toprule
Stage & Updated value (CNY) & $100g$ (\%)\\
\midrule
\multicolumn{3}{@{}l}{\emph{P01, Method~A. Fixed $U=2{,}570{,}301.96$~CNY}}\\
Device DP & $L=2{,}535{,}458.90$ & 1.37423\\
Daily subset & $L=2{,}540{,}095.72$ & 1.18918\\
Mask and inventory & $L=2{,}562{,}919.75$ & 0.28804\\
\midrule
\multicolumn{3}{@{}l}{\emph{P02, Method~B. Fixed $L=12{,}567{,}974.01$~CNY}}\\
Before block updates & $U=12{,}614{,}083.54$ & 0.36688\\
After block updates & $U=12{,}613{,}328.46$ & 0.36087\\
Shifted storage plans & $U=12{,}608{,}445.93$ & 0.32202\\
Staggered pumping & $U=12{,}601{,}849.33$ & 0.26954\\
\bottomrule
\end{tabular*}
\end{table}

On P02, Method~B held the lower bound fixed during its final
improvements. The first feasible candidate cost 12,706,367.19~CNY.
By the start of block improvement, the search had reduced this cost
to 12,614,083.54~CNY. Continuous block updates saved a further
755.09~CNY. Rebuilding the commitment with shifted storage production
and then staggered pumping reduced the cost by another
11,479.13~CNY. The last accepted pattern brought the gap below
0.3\%.

\subsection{Storage Headroom and Binding Sections}
\label{sec:results_physics}

\begin{figure*}[t]
\centering
\includegraphics[width=0.98\textwidth]{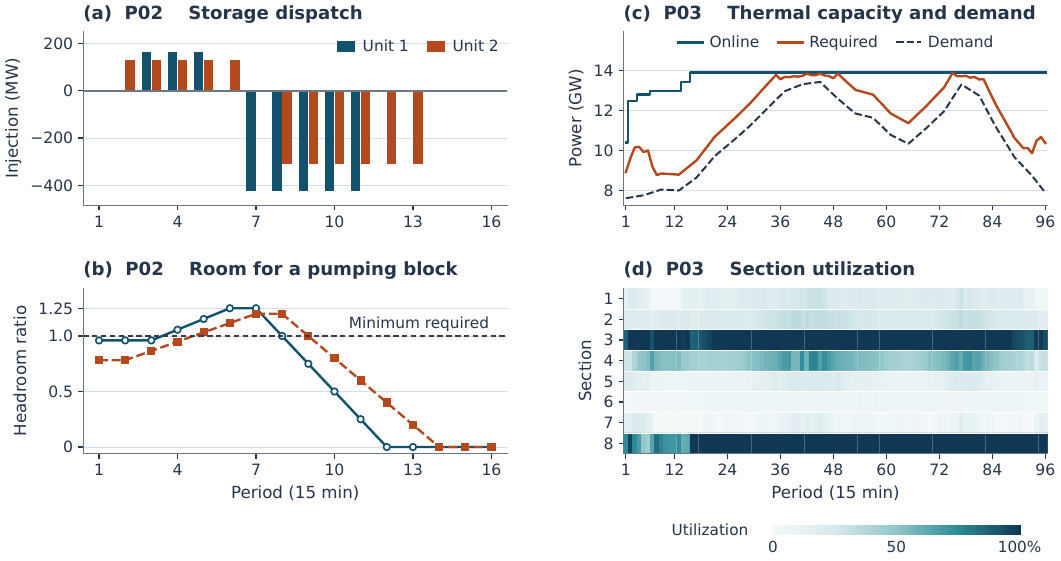}
\caption{Verified dispatches for P02 (Method~B) and P03 (Method~A).
(a) Positive injection denotes generation and negative injection
denotes pumping. (b) Available reservoir space at the start of each
period divided by the energy of a minimum pumping block. The
threshold applies when starting a full block. (c) Required thermal
capacity equals thermal output plus $0.1D_t$. (d) Absolute flow
divided by the rating of each monitored section.}
\label{fig:physical-traces}
\end{figure*}

On P02, the first two reservoirs had 409 and 303~MWh of available
space at the start of the day. The shortest complete pumping blocks required
$4(0.25)(426)=426$ and $5(0.25)(310)=387.5$~MWh.
As Fig.~\ref{fig:physical-traces}(a) and (b) show, unit~1 generated
in periods 3--5 and unit~2 in periods 2--6. After one idle period
each, their pumping blocks began in periods 7 and 8 with 532.5 and
465~MWh of headroom. Both units met their terminal energy requirements.
Across the four units, total pumping energy equaled total generation
under each method. The totals were 2,415.75~MWh for Method~B and
1,601.50~MWh for Method~A. At peak demand, the corresponding reserve
surpluses were 8.66~MW and zero.

\begin{table*}[t]
\centering
\caption{Stress Systems and Operating Conditions Under Method~A}
\label{tab:stress-design}
\small
\begin{tabular*}{\textwidth}{@{\extracolsep{\fill}}lrrrrrrrrrr@{}}
\toprule
& \multicolumn{7}{c}{System data} & \multicolumn{3}{c}{Verified dispatch}\\
\cmidrule(lr){2-8}\cmidrule(l){9-11}
System & $G$ & $S$ & $K$ & Peak (MW) & $P^{\rm tot}$ (MW) & $\eta_{\rm pk}$ (\%) & Binaries & Active PS & Binding & Surplus (MW)\\
\midrule
P04 & 64 & 5 & 48 & 9,129.71 & 10,286.76 & 97.63 & 7,104 & 5 & 14 & 22.38\\
P05 & 72 & 6 & 48 & 10,915.11 & 12,298.44 & 97.63 & 8,064 & 6 & 43 & 10.36\\
P06 & 118 & 9 & 48 & 16,818.93 & 18,950.48 & 97.63 & 13,056 & 9 & 7 & 9.42\\
P07 & 1,500 & 144 & 80 & 194,319.64 & 239,987.50 & 89.07 & 171,648 & 139 & 91 & 1,639.87\\
\midrule
P08 & 500 & 50 & 2 & 68,169.87 & 83,134.00 & 90.20 & 57,600 & 49 & 0 & 63.00\\
\bottomrule
\end{tabular*}
\par\smallskip
\begin{minipage}{\textwidth}\footnotesize
$G$, $S$, and $K$ count thermal units, pumped-storage units, and sections.
The binary count includes all thermal and storage states.
Active PS counts storage units used during the day. Binding counts periods
with at least one binding section. Surplus is the minimum thermal reserve
above the 10\% requirement.
\end{minipage}
\end{table*}

On P03, peak demand of 13,446~MW in period 45 was supplied by
12,515.80~MW of thermal generation and 930.20~MW of net storage
injection. The 13,913~MW of online thermal capacity left
52.60~MW above the required reserve. The smallest reserve surplus,
11.585~MW, occurred in period 75. Thus the tightest capacity
condition occurred well after the demand peak
[Fig.~\ref{fig:physical-traces}(c)].

We count a section as binding when its absolute flow divided by its
rating is within $10^{-8}$ of one. On P03, sections 3 and 8 were
binding in 78 and 81 periods, respectively
[Fig.~\ref{fig:physical-traces}(d)]. At least one section was binding
in 93 periods, and both were binding in 66. The reference schedule
had a binding section in 86 periods. At the peak, both sections
were binding even though thermal reserve exceeded the requirement.

\subsection{Stress Tests}
\label{sec:results_stress}

\subsubsection{Capacity and transmission stress}
Table~\ref{tab:stress-design} compares the five stress tests under
Method~A. Before storage dispatch, peak demand plus reserve
requires a fraction $\eta_{\rm pk}=1.1\max_t D_t/P^{\rm tot}$ of
installed thermal capacity $P^{\rm tot}=\sum_i\overline P_i$.

We generated four synthetic systems by sampling units from
shuffled copies of two parent fleets. The generator scales unit
capacities and ramp limits by factors from 0.85 to 1.15, perturbs
the corresponding offer costs, and rescales the parent load profile
between the initial thermal output and a prescribed peak.
P04, P05, and P06 use P02 as the parent, and P07 uses P03.
Regeneration with fixed random seeds reproduced all 40 input files.

The generator ranks buses by the average full-output offer per MW.
The first section assigns sensitivity $+0.23$ to buses below the
median and $-0.19$ to the remaining buses. For a given load, moving
100~MW from the second group to the first increases the section flow
by 42~MW. The offset at period $t$ equals $D_t$ times the
capacity-weighted mean sensitivity. The first section is rated at
2.1\% of $P^{\rm tot}$ on P04, P05, and P06 and at 0.6\% on P07.
Each other synthetic section has a rating of 4.9\%.
P08 retains the two section limits specified in its input data.

\begin{table*}[t]
\centering
\caption{Stress-Test Results for Three Cold Starts per Distinct Procedure}
\label{tab:stress}
\small
\begin{tabular*}{\textwidth}{@{\extracolsep{\fill}}llcrrrrr@{}}
\toprule
System & Method & Target & First (s) & Wall (s) [min, max] & $U$ (CNY) & $L$ (CNY) & $100g$ (\%)\\
\midrule
P04 & A & 3/3 & 0.899 & 2.827 [2.825, 2.847] & 15,421,579.41 & 15,375,498.39 & 0.29970\\
    & B & 3/3 & 0.113 & 2.100 [2.087, 2.203] & 15,421,579.41 & 15,375,498.39 & 0.29970\\
    & C & 0/3 & n/a & 10.812 [10.648, 11.606] & \multicolumn{3}{l}{Time limit, no incumbent}\\
\addlinespace[2pt]
P05 & A & 3/3 & 0.707 & 1.097 [1.091, 1.116] & 18,813,436.86 & 18,758,161.25 & 0.29467\\
    & B & 3/3 & 0.131 & 0.519 [0.518, 0.533] & 18,813,436.86 & 18,758,161.25 & 0.29467\\
    & C & 0/3 & n/a & 11.652 [10.485, 11.831] & \multicolumn{3}{l}{Time limit, no incumbent}\\
\addlinespace[2pt]
P06 & A & 3/3 & 3.186 & 4.034 [4.008, 4.162] & 29,141,697.34 & 29,057,404.04 & 0.29009\\
     & B & 3/3 & 0.094 & 0.831 [0.823, 0.864] & 29,141,697.34 & 29,057,404.04 & 0.29009\\
     & C & 0/3 & n/a & 14.342 [12.899, 14.530] & \multicolumn{3}{l}{Time limit, no incumbent}\\
\addlinespace[2pt]
P07 & A & 3/3 & 0.367 & 0.555 [0.552, 0.560] & 439,025,510.06 & 437,713,461.38 & 0.29975\\
      & C & 0/3 & n/a & 12.714 [11.948, 13.654] & \multicolumn{3}{l}{Time limit, no incumbent}\\
\midrule
P08 & A & 3/3 & 0.270 & 0.336 [0.323, 0.394] & 121,117,378.50 & 120,912,273.05 & 0.16963\\
     & C & 0/3 & n/a & 10.243 [10.219, 10.456] & \multicolumn{3}{l}{Time limit, no incumbent}\\
\bottomrule
\end{tabular*}
\par\smallskip
\begin{minipage}{\textwidth}\footnotesize
The 10-s budget, timing conventions, and quality test are those of
Table~\ref{tab:main-results}. For fleets with more than 120 thermal units, Methods~A and~B
execute the same procedure. For P07 and P08, the three runs per
system are therefore reported only once, under Method~A.
\end{minipage}
\end{table*}

\begin{figure*}[t]
\centering
\includegraphics[width=0.98\textwidth]{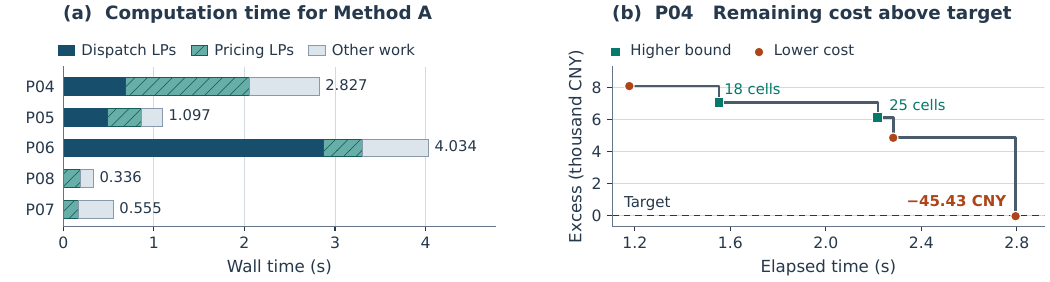}
\caption{Computation time and progress toward the quality target.
(a) Each bar represents the run of Method~A with the median wall time.
Other work includes construction, checks, device DPs, and file output.
(b) The final five improvements on P04, plotted at median checkpoint
times. The ordinate is $U+0.05-1.003L$. A negative value meets the target.}
\label{fig:stress}
\end{figure*}

\subsubsection{Effect of the dispatch procedure}
Method~A met the target in all 15 stress runs
(Table~\ref{tab:stress}). Before switching to sequential dispatch,
it solved five infeasible fixed-pattern dispatch LPs on P04, three
on P05, and six on P06. By starting with sequential dispatch,
Method~B obtained the same schedules and bounds with median wall
times shorter by 25.7\%, 52.7\%, and 79.4\%, respectively.
All 15 runs of Method~C reached the time limit before returning a
feasible solution. The longest run took 14.530~s on P06, including
14.421~s inside the solver call.

The dominant solver cost differed even at fixed $\eta_{\rm pk}$
and $K$ [Fig.~\ref{fig:stress}(a)]. On P06, six dispatch LPs
accounted for 2.867~s of the 4.034-s run. Method~B cut the median
time to first feasibility from 3.186 to 0.094~s. On P04, pricing
took 1.365~s, nearly twice the 0.686~s spent on dispatch LPs.

\subsubsection{Joint improvement of cost and bound}
On P04, the first saved schedule used 41 thermal startups and left
all five storage units idle. The final schedule used 30 startups and
cycled 3,181~MWh through the five reservoirs. Startup costs fell by
256,091.51~CNY. Thermal production and storage costs rose by
62,565.59 and 25,396.57~CNY, respectively, yielding a net saving of
168,129.35~CNY, or 1.08\% of the initial cost. P05 and P06 had
three and five fewer startups, with net savings of 47,854.06 and
29,446.91~CNY, respectively.

Figure~\ref{fig:stress}(b) traces the last steps on P04. By the end
of the first round of staggered pumping plans, the gap had fallen
from 1.44745\% to 0.35248\%. At fixed $U$, refining
the pricing model from 13 to 18 and then 25 time cells increased
$L$ by 1,939.47~CNY and reduced the gap to 0.33982\%. Two further
changes in the operating pattern reduced $U$ by 6,167.49~CNY.
The final cost cleared the threshold in~\eqref{eq4:numerical-stop}
by 45.43~CNY.

\subsubsection{Large fleets and network loading}
P07 had 171,648 binary decisions, 816,768 columns, and 1,942,944
rows in the full formulation. The pricing LP used 81 thermal groups
and 20 storage groups. With seven
time cells and the first section, the LP had 5,537 rows and 2,688
columns. This single solver call took a median of 0.164~s.
The device DPs evaluated all 1,644 units over 96 periods, and the
dispatch check covered all 7,680 section-period pairs.

The first synthetic section reached its positive limit in 91 periods
on P07, compared with 14, 43, and 7 periods on P04, P05, and P06.
On P07 the other 79 sections reached at most 10.59\% of their
ratings. At peak demand, net storage injection was 16,882.20~MW.
On P08, section utilization peaked at 26.46\%, and 49 of 50
storage units operated. Both systems used sequential dispatch and
met the target with their first feasible schedules.

On P06, demand fell by 1,454.10~MW between
periods 45 and 50, while net storage injection fell by 1,638.30~MW.
Thermal output therefore increased by 184.20~MW. With online
capacity fixed at 16,766.90~MW, this increase used 184.20~MW of
headroom, while the reserve requirement fell by only 145.41~MW.
The difference of 38.79~MW accounts for the decline in reserve
surplus from 48.21~MW to its daily minimum of 9.42~MW.
The most heavily loaded
section then carried only 66.27\% of its rating. On P07 the
minimum surplus occurred in period 77. The first section was at
its limit even with 1,639.87~MW of spare capacity above the
reserve requirement.

\subsection{Verification Across All Systems}
Method~A met the target in all 24 runs across eight systems.
Method~B met it in 12 of 18 runs on the six systems where its
procedure differed from that of Method~A. All 36 exported
schedules passed the independent audit. The largest constraint
residual was below $6\times10^{-10}$ in the corresponding physical
units. The forward DP reproduced the base bounds to within
$2\times10^{-6}$~CNY. The comparison excluded the additional small-system bounds.

\section{Conclusion}
\label{sec:conclusion}

How much time to spend on dispatch depends in part on the
strength of the lower bound. On P01, two schedules were close in
cost, but the gap remained above target until we tightened the
bound. On P02, Method~B reached the target by lowering cost at
a fixed bound. On P04, refining prices and changing the operating
pattern both narrowed the gap.

The fleet-size rule selected LP dispatch for both P03 and P06,
with 104 and 118 thermal units, respectively. Only Method~A found a feasible schedule on
P03, where two sections were simultaneously binding in 66 periods.
On P04--P06, Method~B avoided infeasible dispatch LPs and obtained
the same schedules sooner. These results suggest testing whether
estimates of congestion at individual sections help select the
initial dispatch procedure.

\subsection*{Scope of the Results}
Each system covers one day with deterministic demand, thermal
reserve, and linear section limits. The four synthetic systems
share two parent profiles. Only one of 80 sections reached its
limit on P07, and the P08 ratings remain incompletely calibrated.
The tests do not establish performance under widespread congestion
or contingency constraints. Method~C used an internal tolerance
tighter than the 0.3\% target and returned no feasible schedule
within the budget, precluding a time-to-target comparison.

\subsection*{Data and Code Availability}
The underlying datasets are not publicly available at this time.
The solver implementation and reproduction scripts are not
included with this article.

\bibliographystyle{IEEEtran}
\bibliography{references}
\end{document}